\documentclass[11pt,a4paper]{article}

\usepackage[margin=2.5cm]{geometry}
\usepackage[T1]{fontenc}
\usepackage{lmodern}
\usepackage{microtype}
\usepackage{amsmath,amsfonts,amssymb,amsthm}
\usepackage{graphicx}
\usepackage{booktabs}
\usepackage{array}
\usepackage{authblk}
\usepackage[hidelinks]{hyperref}
\usepackage{orcidlink}

\newtheorem{proposition}{Proposition}
\theoremstyle{definition}

\newcommand{\E}{\mathbb{E}}
\newcommand{\Var}{\operatorname{Var}}
\newcommand{\Cov}{\operatorname{Cov}}
\newcommand{\MSD}{\operatorname{MSD}}
\newcommand{\fdd}{\overset{\mathrm{f.d.d.}}{=}}

\title{Tempered fractional Langevin-type models}
\author[1,*]{Krzysztof Burnecki\,\orcidlink{0000-0002-1754-4472}}
\author[1,2,3]{Aleksei Chechkin\,\orcidlink{0000-0002-3803-1174}}
\author[4,*]{Farzad Sabzikar\,\orcidlink{0000-0003-0086-4776}}

\affil[1]{Faculty of Pure and Applied Mathematics, Hugo Steinhaus Center,
Wroc{\l}aw University of Science and Technology, Wroc{\l}aw, Poland}
\affil[2]{Max Planck Institute of Microstructure Physics, 06120 Halle, Germany}
\affil[3]{Akhiezer Institute for Theoretical Physics, National Science Center
``Kharkov Institute of Physics and Technology'', Kharkov 61108, Ukraine}
\affil[4]{Department of Statistics, Iowa State University, Ames, IA 50011, USA}
\affil[*]{Corresponding authors:
\href{mailto:krzysztof.burnecki@pwr.edu.pl}{krzysztof.burnecki@pwr.edu.pl},
\href{mailto:sabzikar@iastate.edu}{sabzikar@iastate.edu}}
\date{}

\hypersetup{
  pdftitle={Tempered fractional Langevin-type models},
  pdfauthor={Krzysztof Burnecki, Aleksei Chechkin, Farzad Sabzikar},
  pdfkeywords={tempering, fractional calculus, semi-long memory, fractional Brownian motion, anomalous diffusion}
}

\begin{document}
\maketitle

\begin{abstract}
We introduce and analyze three tempered fractional Langevin-type models for describing transient anomalous diffusion with long-time variance plateaus. The models are constructed using the tempered Caputo fractional derivative and driven by Gaussian white noise, fractional Gaussian noise, and tempered fractional Gaussian noise. For each case, we establish parameter conditions that ensure well-defined solutions and derive key statistical characteristics, including explicit expressions for the mean-squared displacement and covariance function. We show that, for fixed $\alpha$, $\lambda$, and $H$, tempering of the fractional Gaussian noise increases the variance for $H<1/2$, decreases it for $H>1/2$, and leaves it unchanged for $H=1/2$. 
We also compare the proposed models with three classes of tempered fractional Brownian motion. All have short-time power-law scaling, but their long-time regimes differ substantially.
The proposed framework provides flexible models for systems exhibiting transient anomalous diffusion with a finite response scale. Numerical simulations support the theoretical findings and illustrate the crossover between the short- and long-time regimes.
\end{abstract}


\section{Introduction}

Fractional Brownian motion (FBM) was introduced by Kolmogorov as a generic example of a random self-similar Gaussian process with stationary increments \cite{kol40a,kol40b}. It gained significant attention following the seminal work of Mandelbrot and van Ness \cite{mannes68}, who highlighted the direct relevance of this process to phenomena exhibiting long-range dependence in physics, hydrology, and finance. In their work, the authors also established an explicit integral representation of FBM and introduced fractional Gaussian noise (FGN), the increment process of FBM. For $H>1/2$, the autocorrelation function of FGN exhibits slow power-law decay, a hallmark of long-range
dependence \cite{beran2016long}.

FBM and FGN models and related methods have been applied in engineering \cite{dekking99}, hydrology \cite{molz}, astrophysics \cite{miville2003}, climate science \cite{thapa-largedev}, biology \cite{hoefling}, and movement ecology \cite{vilk2022unravelling,vilk2022}. FBM has become one of the fundamental models for describing anomalous diffusion, in which the mean-squared displacement (MSD), or the process variance, grows nonlinearly over time, such that MSD 
$\propto t^\mu$. The value of the diffusion exponent $\mu=1$ corresponds to ordinary Brownian motion (or Wiener process), which exhibits normal diffusion. In FBM processes, $\mu$ can range between 0 and 1 (subdiffusion, or slow diffusion) or between 1 and 2 (superdiffusion, or fast diffusion). Related discrete-time models include autoregressive fractionally integrated moving average models, which have been used in cellular dynamics and solar-flare data \cite{Burneckietal2012,Burnecki2012FractionalPA,burnecki_astro}.

Extensions and generalizations of FBM have led to the development of models aimed at explaining patterns that cannot be described by the canonical model. Among these, we find the Riemann--Liouville FBM \cite{wei}, fractional Langevin equation motion \cite{lutz}, tempered models describing transient anomalous diffusion \cite{MeerschaertsabzikarTFBM,molina,Sabzikar_et_al_2022}, their discrete counterparts   \cite{Sabzikar_et_al_2022,kabalaetal21},
multifractional models \cite{stoev}, non-Markovian random diffusivity models \cite{wang}, and processes with random exponents \cite{michalPRL}, \cite{hubertChaos1}.

Tempering is not a unique operation, and its location in a model matters. Exponential tempering of the moving-average kernel of FBM gives TFBM of the first kind (TFBMI) and produces semi-long-range dependence: the process preserves fractional behavior over intermediate scales while the large-scale dependence is cut off \cite{MeerschaertsabzikarTFBM,meerschaert2014stochastic}. TFBM of the second kind (TFBMII) adds a compensating integral term; it has the same local fractional behavior but markedly different low-frequency and large-time properties \cite{SurgailisFarzadTFSMII,Azmoodeh2022}. In Langevin and generalized Langevin equations, truncating power-law noise or memory correlations can instead generate a crossover from anomalous to normal diffusion and provides a quantitative description of lipid-bilayer dynamics \cite{molina}. Recent work on the fractional Langevin equation far from equilibrium
(FLEFE) has also emphasized that the Riemann--Liouville construction
starting at $t=0$ carries aging and nonergodic features that are not
visible from the ensemble MSD alone \cite{wei}.
From a statistical perspective, autocovariance, detrended moving average, and time average MSD statistics can distinguish between different classes of tempered fractional Brownian motion \cite{Macioszek2025Testing}.

In this paper, we focus on tempered generalizations of FBM. Tempering introduces a finite scale in the response or the noise, but need not remove long-range dependence. Physical cutoffs can arise from shielding in plasmas \cite{nicholson1983}, finite relaxation times in polymers \cite{panja2010generalized}, or crowding and structural constraints in lipid membranes \cite{matti2013}. We follow \cite{wei}, where three Langevin-type models of FBM-like behavior were compared, namely
\begin{enumerate}
\item[(1a)] Riemann--Liouville fractional Brownian motion, formally defined by
\begin{equation}\label{RLFBM}
\frac{d^\alpha x(t)}{dt^\alpha}=\xi(t),
\end{equation}
where $\xi(t)$ is centered Gaussian white noise;
\item[(1b)] Kolmogorov--Mandelbrot--van Ness model, written formally as
\begin{equation}\label{KMVN}
\frac{dx(t)}{dt}=\xi_H(t),
\end{equation}
where $\xi_H(t)$ denotes fractional Gaussian noise associated with FBM;
\item[(1c)] the fractional Langevin equation
\begin{equation}\label{FLE}
\frac{d^\alpha x(t)}{dt^\alpha}=\zeta_\alpha(t),
\end{equation}
where the left-hand side contains a Caputo fractional derivative and the noise $\zeta_\alpha(t)$ is related to the memory kernel through a fluctuation--dissipation relation.
\end{enumerate}

Motivated by (1a)--(1c), we study three tempered Langevin-type models. Model~1 is the tempered counterpart of (1a), in which the fractional Caputo derivative is replaced by its tempered analogue while the process is driven by Gaussian white noise. Model~2 corresponds to (1b): the first-order derivative in the Langevin equation for FBM is replaced by a tempered Caputo fractional derivative, while the driving noise is fractional Gaussian noise. Model~3 is motivated by (1c) and tempers both the Caputo derivative and the noise, using tempered fractional Gaussian noise of the second kind. It does not impose a fluctuation--dissipation relation.

For all three models, we derive integral representations, determine the parameter ranges for which the processes are well-defined, and study their covariance and MSD properties. We pay particular attention to the short- and long-time variance asymptotics and to the role played by the different tempering mechanisms. In particular, we establish how the effect of noise tempering on the variance depends on the Hurst exponent of the driving noise. We then compare the resulting processes with tempered fractional Brownian motions of the first, second, and third kinds. This comparison shows that closely related fractional models may exhibit similar short-time scaling while displaying substantially different long-time behavior.

The remainder of the paper is organized as follows. Section~\ref{sec:tempcalc} introduces the required elements of tempered fractional calculus, with particular emphasis on the tempered Caputo fractional derivative and its relation to the corresponding Riemann--Liouville tempered fractional derivative. In Section~\ref{sec:models}, we formulate and analyze the three tempered Langevin-type models and derive their main statistical properties and asymptotic behavior. Section~\ref{sec:comp} compares these models with the three principal classes of tempered fractional Brownian motion. Finally, Section~\ref{sec:con} summarizes the main results and discusses the implications of the different tempering mechanisms.

\section{Tempered fractional calculus}
\label{sec:tempcalc}

In this section, we briefly recall the main concepts of tempered fractional calculus that are required for the construction and analysis of the proposed models. In particular, we introduce the tempered Caputo fractional derivative, discuss its integral representation, and present its basic analytical properties, including its Laplace transform. These tools provide the mathematical foundation for formulating tempered fractional Langevin-type equations and will be used throughout the subsequent sections.

We distinguish here between the left-sided Caputo fractional derivative, its tempered counterpart on $[0,\infty)$, the corresponding left-sided tempered fractional integral, the positive and negative Riemann--Liouville tempered fractional derivatives on $\mathbb R$, and the normalized tempered fractional derivative associated with the one-sided tempered stable operator. These objects are closely related, but they should not be identified with one another. We denote the Laplace transform of \(f\) by
\begin{equation}
\widetilde f(s)
:=
\mathcal L\{f\}(s)
=
\int_0^\infty e^{-st}f(t)\,dt,
\qquad s>0.
\label{eq:laplace-transform}
\end{equation}

We first recall the standard left-sided Riemann--Liouville fractional
integral and Caputo fractional derivative; see, e.g., \cite{meerschaert2019stochastic}.
For $\beta>0$, the left-sided Riemann--Liouville fractional integral starting from $0$ is
\begin{equation}\label{eq:RL-integral}
I_{0+}^{\beta}h(t)
:=\frac{1}{\Gamma(\beta)}
\int_0^t (t-u)^{\beta-1}h(u)\,du.
\end{equation}
Let $\alpha>0$ be non-integer and let $n\in\mathbb N$ be the unique integer such that $n-1<\alpha<n$. The left-sided Caputo fractional derivative of order $\alpha$ is defined by
\begin{equation}\label{eq:Caputo-classical}
{}^{\mathrm C}D_{0+}^{\alpha}h(t)
:=I_{0+}^{n-\alpha}h^{(n)}(t)
=\frac{1}{\Gamma(n-\alpha)}
\int_0^t (t-u)^{n-\alpha-1}h^{(n)}(u)\,du.
\end{equation}
For an integer order $\alpha=n$, we set
${}^{\mathrm C}D_{0+}^{n}h=h^{(n)}$. The subscript $0+$ indicates that the operator is left-sided with integration starting from $0$.

For $\lambda>0$, we define the left-sided tempered Caputo fractional derivative by exponential conjugation,
\begin{equation}\label{eq:Caputo_tempered}
\partial_t^{\alpha,\lambda}f(t)
:=e^{-\lambda t}\,{}^{\mathrm C}D_{0+}^{\alpha}
\bigl(e^{\lambda\,\cdot}f(\cdot)\bigr)(t),
\end{equation}
see, e.g., \cite{LiDengZhao2019Tempered}. Hence, for $n-1<\alpha<n$,
\begin{equation}\label{eq:Caputo_tempered_general}
\partial_t^{\alpha,\lambda}f(t)
=\frac{e^{-\lambda t}}{\Gamma(n-\alpha)}
\int_0^t (t-u)^{n-\alpha-1}
\frac{d^n}{du^n}\bigl(e^{\lambda u}f(u)\bigr)\,du.
\end{equation}
For an integer order $\alpha=n$,
\begin{equation}\label{eq:Caputo_tempered_integer}
\partial_t^{n,\lambda}f(t)
=e^{-\lambda t}\frac{d^n}{dt^n}\bigl(e^{\lambda t}f(t)\bigr)
=\left(\frac{d}{dt}+\lambda\right)^n f(t).
\end{equation}
If
\[
f_{\lambda,j}:=
\left.\frac{d^j}{dt^j}\bigl(e^{\lambda t}f(t)\bigr)\right|_{t=0+},
\qquad j=0,\ldots,n-1,
\]
and $\widetilde f(s)=\mathcal L\{f\}(s)$, then
\begin{equation}\label{eq:Laplace_caputo_general}
\mathcal L\{\partial_t^{\alpha,\lambda}f\}(s)
=(s+\lambda)^\alpha\widetilde f(s)
-\sum_{j=0}^{n-1}(s+\lambda)^{\alpha-1-j}f_{\lambda,j}.
\end{equation}
For integer $\alpha=n$, the same identity follows directly from \eqref{eq:Caputo_tempered_integer}.

The corresponding left-sided tempered fractional integral is \cite{TFC}
\begin{equation}\label{eq:tempered-integral}
I_{0+}^{\alpha,\lambda}g(t)
:=\frac{1}{\Gamma(\alpha)}
\int_0^t (t-u)^{\alpha-1}e^{-\lambda(t-u)}g(u)\,du
=e^{-\lambda t}I_{0+}^{\alpha}\bigl(e^{\lambda\,\cdot}g(\cdot)\bigr)(t),
\end{equation}
with Laplace transform
\begin{equation}\label{eq:tempered-integral-lt}
\mathcal L\{I_{0+}^{\alpha,\lambda}g\}(s)
=(s+\lambda)^{-\alpha}\widetilde g(s).
\end{equation}
Thus, when the initial quantities $f_{\lambda,j}$ vanish, $I_{0+}^{\alpha,\lambda}$ inverts the tempered Caputo derivative in the Laplace-transform sense.

For $0<\alpha<1$, \eqref{eq:Caputo_tempered_general} takes the particularly simple form
\begin{equation}\label{eq:Caputo_tempered_integral}
\partial_t^{\alpha,\lambda}f(t)
=\frac{1}{\Gamma(1-\alpha)}
\int_0^t (t-u)^{-\alpha}e^{-\lambda(t-u)}
\bigl(f'(u)+\lambda f(u)\bigr)\,du,
\end{equation}
and
\begin{equation}\label{eq:Laplace_caputo}
\mathcal L\{\partial_t^{\alpha,\lambda}f\}(s)
=(s+\lambda)^\alpha\widetilde f(s)
-(s+\lambda)^{\alpha-1}f(0).
\end{equation}

We next recall the positive and negative Riemann--Liouville tempered fractional derivatives on $\mathbb R$. With the Fourier-transform convention
\[
\widehat g(k):=\mathcal F\{g\}(k)=\int_{\mathbb R}e^{ikt}g(t)\,dt,
\]
for $\alpha>0$ their Fourier multipliers are (see \cite{meerschaert2014stochastic})
\begin{equation}\label{eq:RL-tempered-fourier}
\mathcal F\{\mathbb D_{\pm}^{\alpha,\lambda}g\}(k)
=(\lambda\mp ik)^\alpha\widehat g(k).
\end{equation}
For $0<\alpha<1$, the positive derivative admits the integral representation
\begin{equation}\label{eq:temperedfractionalderivativepositive}
\mathbb D_+^{\alpha,\lambda}g(t)
=\lambda^\alpha g(t)
+\frac{\alpha}{\Gamma(1-\alpha)}
\int_{-\infty}^t
\frac{g(t)-g(u)}{(t-u)^{1+\alpha}}
 e^{-\lambda(t-u)}\,du,
\end{equation}
and the negative derivative is
\begin{equation}\label{eq:temperedfractionalderivativenegative}
\mathbb D_-^{\alpha,\lambda}g(t)
=\lambda^\alpha g(t)
+\frac{\alpha}{\Gamma(1-\alpha)}
\int_t^{\infty}
\frac{g(t)-g(u)}{(u-t)^{1+\alpha}}
 e^{-\lambda(u-t)}\,du.
\end{equation}
These are the Riemann--Liouville tempered fractional derivatives of \cite{meerschaert2014stochastic}.

For $0<\alpha<1$, it is useful to separate the term $\lambda^\alpha g(t)$. Define the normalized positive tempered fractional derivative
\begin{equation}\label{eq:temperted_generator}
\mathcal A_{\alpha,\lambda}g(t)
:=\mathbb D_+^{\alpha,\lambda}g(t)-\lambda^\alpha g(t)
=\frac{\alpha}{\Gamma(1-\alpha)}
\int_0^\infty
\bigl(g(t)-g(t-y)\bigr)e^{-\lambda y}y^{-1-\alpha}\,dy.
\end{equation}
This is the normalized tempered derivative associated with the one-sided tempered stable operator. Integrating by parts gives
\begin{equation}\label{eq:generator-ibp}
\mathcal A_{\alpha,\lambda}g(t)
=\frac{1}{\Gamma(1-\alpha)}
\int_0^\infty y^{-\alpha}e^{-\lambda y}
\bigl(g'(t-y)+\lambda g(t-y)-\lambda g(t)\bigr)\,dy.
\end{equation}
Since
\begin{equation}\label{eq:killing-term}
\frac{\lambda g(t)}{\Gamma(1-\alpha)}
\int_0^\infty y^{-\alpha}e^{-\lambda y}\,dy
=\lambda^\alpha g(t),
\end{equation}
adding $\lambda^\alpha g(t)$ to \eqref{eq:generator-ibp} and using \eqref{eq:temperted_generator} yields the equivalent representation:
\begin{equation}\label{eq:RL-tempered-derivative-integral}
\mathbb D_+^{\alpha,\lambda}g(t)
=\frac{1}{\Gamma(1-\alpha)}
\int_0^\infty y^{-\alpha}e^{-\lambda y}
\bigl(g'(t-y)+\lambda g(t-y)\bigr)\,dy.
\end{equation}
This calculation makes explicit the relation between the normalized tempered derivative and the Riemann--Liouville tempered derivative.

Finally, let $\bar f$ be the zero extension of a function $f$ defined on $[0,\infty)$,
\[
\bar f(t):=f(t)\mathbf 1_{[0,\infty)}(t).
\]
For $0<\alpha<1$, the tempered Caputo and positive Riemann--Liouville tempered derivatives satisfy
\begin{equation}\label{eq:caputoRiemannderivative}
\partial_t^{\alpha,\lambda}f(t)
=\mathbb D_+^{\alpha,\lambda}\bar f(t)
-\frac{f(0)e^{-\lambda t}t^{-\alpha}}{\Gamma(1-\alpha)}.
\end{equation}
In particular, if $f(0)=0$, then
\begin{equation}\label{eq:der}
\partial_t^{\alpha,\lambda}f(t)
=\mathbb D_+^{\alpha,\lambda}\bar f(t).
\end{equation}
This is the tempered analogue of the usual relation between the Caputo and Riemann--Liouville fractional derivatives.

\section{Tempered fractional Langevin models}
\label{sec:models}
In this section, we introduce and analyze three classes of tempered fractional Langevin-type models constructed using the tempered Caputo fractional derivative. For each case, we formulate the corresponding stochastic equation, establish conditions ensuring the existence of well-defined solutions, and derive their main statistical properties, including MSD (variance), covariance structure, and scaling
behavior. Particular attention is devoted to the impact of tempering on the transition from
short-time power-law growth to bounded fluctuations at long times.

Let $Z$ be a centered Gaussian process and let $\xi(t)$ denote the associated driving noise, formally written as $\xi(t)=dZ(t)/dt$. We interpret the tempered fractional equation with zero initial conditions through the following stochastic convolution of Riemann--Liouville type:
\begin{equation}\label{eq:general-mild}
X(t)
=\frac{1}{\Gamma(\alpha)}
\int_0^t (t-u)^{\alpha-1}e^{-\lambda(t-u)}\,dZ(u),
\qquad t\geq0,
\end{equation}
Here, zero initial conditions mean that the homogeneous terms associated with $f_{\lambda,j}$ in \eqref{eq:Laplace_caputo_general} are omitted, without requiring pathwise derivatives of $X$ at $t=0$. For $Z=B$, where $B$ is standard Brownian motion, the integral is an It\^o integral. For fractional or tempered fractional Brownian motion, it is a deterministic Wiener integral. All three processes are centered and start at the origin. Consequently,
\begin{equation}\label{eq:msd-var}
\MSD(t)=\E[(X(t)-X(0))^2]=\Var[X(t)].
\end{equation}

The white noise convolution in Model~1 is meaningful for every $\alpha>1/2$. Models~2 and~3 are kept in the original fractional-order range $0<\alpha<1$: in this range the endpoint singularity of the kernel gives the high-frequency behavior used in their spectral existence proofs. Extending those two models to $\alpha\geq1$ would require a separate analysis of the finite-time transfer function and is not considered here.

\subsection{Model 1: tempered Caputo fractional derivative and Gaussian white noise}

\begin{proposition}\label{prop:model1temperedfractionalcaputoGaussian}
Let $\alpha>1/2$ and $\lambda>0$. With zero initial conditions, the solution of 
\begin{equation}\label{eq:model1}
\partial_t^{\alpha,\lambda}X(t)=\xi(t),
\end{equation}
where $\xi$ is the Gaussian white noise,
is
\begin{equation}\label{eq:X_representation}
X_{\alpha,\lambda}(t)
=\frac{1}{\Gamma(\alpha)}
\int_0^t (t-u)^{\alpha-1}e^{-\lambda(t-u)}\,dB(u).
\end{equation}
It is a centered Gaussian process with variance
\begin{equation}\label{eq:model1-variance}
\Var[X_{\alpha,\lambda}(t)]
=\frac{(2\lambda)^{1-2\alpha}}{\Gamma(\alpha)^2}
\gamma(2\alpha-1,2\lambda t).
\end{equation}
For every $c>0$,
\begin{equation}\label{eq:model1-scaling}
\{X_{\alpha,\lambda}(ct)\}_{t\geq0}
\fdd
\{c^{\alpha-1/2}X_{\alpha,c\lambda}(t)\}_{t\geq0}.
\end{equation}
For $0\leq s\leq t$ with $t>0$, its covariance is
\begin{equation}\label{eq:model1-covariance}
\begin{split}
\Cov\bigl(X_{\alpha,\lambda}(s),X_{\alpha,\lambda}(t)\bigr)
&=\frac{e^{-\lambda(s+t)}s^\alpha t^{\alpha-1}}
{\Gamma(\alpha)^2}B(1,\alpha)
\\
&\quad\times
\phi_1\left(1,1-\alpha,1+\alpha,\frac{s}{t},2\lambda s\right),
\end{split}
\end{equation}
where $\phi_1$ is the confluent hypergeometric function of two variables.
\end{proposition}

\noindent\textbf{Proof.}
The stochastic integral in \eqref{eq:X_representation} defines the solution. It is well defined if and only if
\[
\int_0^t (t-u)^{2\alpha-2}e^{-2\lambda(t-u)}\,du<\infty,
\]
which is equivalent to $\alpha>1/2$. The variance follows from the It\^o isometry and the substitution $y=2\lambda(t-u)$. Brownian scaling gives \eqref{eq:model1-scaling}. Finally,
\[
\Cov\bigl(X_{\alpha,\lambda}(s),X_{\alpha,\lambda}(t)\bigr)
=\frac{1}{\Gamma(\alpha)^2}
\int_0^s (s-u)^{\alpha-1}(t-u)^{\alpha-1}
 e^{-\lambda(s+t-2u)}\,du,
\]
and the substitution $u=sv$ gives \eqref{eq:model1-covariance}; see also \cite[equation~(23)]{lim2006riemann}. \hfill$\Box$

Model~1 coincides with the Riemann--Liouville fractional oscillator of Lim and Eab \cite{lim2006riemann} after identifying $\lambda$ with the oscillator frequency. In the limit $\lambda\downarrow0$, it reduces to the solution of the FLEFE with zero initial conditions \cite{eab_lim_pre2011,wei}. The stochastic convolution is well defined for every $\alpha>1/2$. In the conventional range $1/2<\alpha<3/2$, the untempered process is L\'evy's Riemann--Liouville formulation of FBM, with $H=\alpha-1/2\in(0,1)$ \cite{wei}. At and above $\alpha=3/2$, the process remains well defined, but first increments no longer play the same role as in ordinary FBM; higher-order increments become relevant for stationarity and ergodicity questions \cite{wei}.

\subsubsection{Asymptotic behavior of the variance}

Using the standard small-argument expansion of the lower incomplete gamma function,
\begin{equation}\label{eq:model1-small-time}
\Var[X_{\alpha,\lambda}(t)]
\sim
\frac{t^{2\alpha-1}}
{(2\alpha-1)\Gamma(\alpha)^2},
\qquad t\downarrow0.
\end{equation}
Thus the local MSD exponent is $\mu=2\alpha-1$. The ranges $1/2<\alpha<1$, $\alpha=1$, and $1<\alpha<3/2$ correspond, respectively, to subdiffusive, normally diffusive, and superdiffusive short-time scaling. The value $\alpha=3/2$ is ballistic, while $\alpha>3/2$ gives a super-ballistic local MSD exponent; this last regime is naturally described through higher-order increments rather than through the standard FBM parametrization.
For large $t$,
\begin{equation}\label{eq:model1-plateau}
\Var[X_{\alpha,\lambda}(t)]
\longrightarrow
\sigma_{1,\infty}^2
:=\frac{\Gamma(2\alpha-1)}
{\Gamma(\alpha)^2(2\lambda)^{2\alpha-1}},
\end{equation}
and
\begin{equation}\label{eq:model1-rate}
\sigma_{1,\infty}^2-\Var[X_{\alpha,\lambda}(t)]
=O\!\left(t^{2\alpha-2}e^{-2\lambda t}\right).
\end{equation}

\subsubsection{Numerical example}
\begin{figure}[t]
\centering
\includegraphics[width=0.7\textwidth]{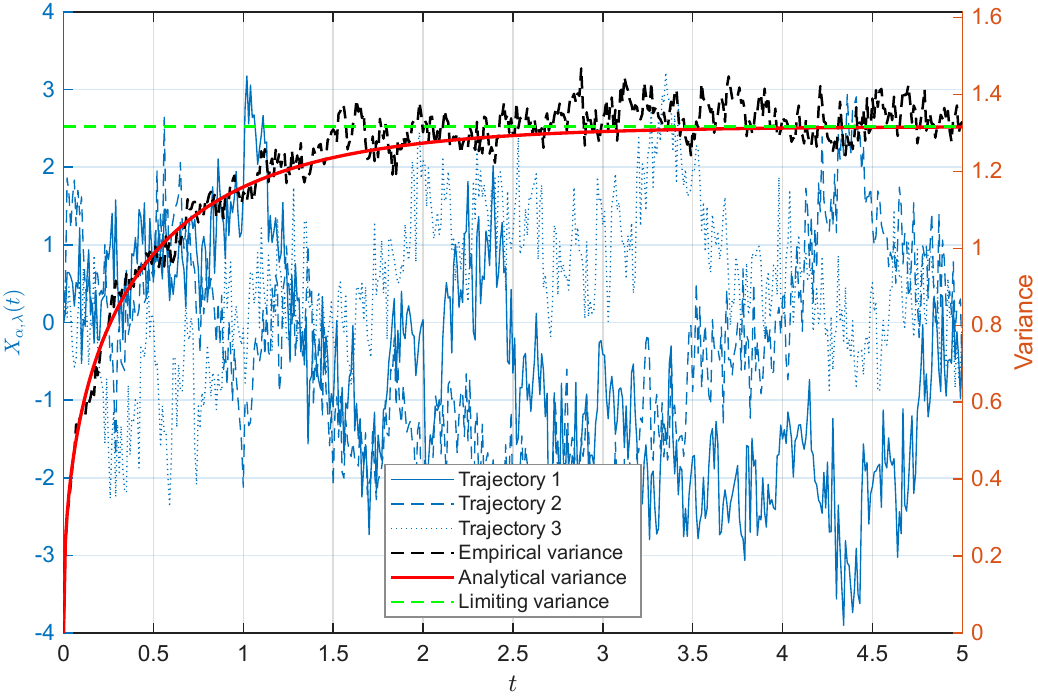}
\caption{Three simulated trajectories of Model~1 for $\alpha=0.7$ and $\lambda=0.5$, together with the empirical variance based on $1000$ trajectories, the exact variance \eqref{eq:model1-variance}, and the limiting variance $\sigma_{1,\infty}^2\approx1.32$. Separate vertical axes are used for the trajectories and the variance.}
\label{fig:fig1}
\end{figure}

Figure~\ref{fig:fig1} illustrates the crossover in Model~1.
The trajectories were generated using the covariance
\eqref{eq:model1-covariance}, and the analytical variance was
evaluated from \eqref{eq:model1-variance}.
For the displayed parameters, the short-time exponent is
$2\alpha-1=0.4$. The variance increases monotonically
towards its limiting value.

\subsection{Fourier transform of the convolution kernel}

For Models~2 and~3 we use the Fourier transform introduced in Section~\ref{sec:tempcalc},
\begin{equation}\label{eq:fourier-convention}
\widehat f(k):=\int_{\mathbb R}e^{iku}f(u)\,du
\end{equation}
and the constant
\begin{equation}\label{eq:CH}
C_H:=\frac{\Gamma(2H+1)\sin(\pi H)}{2\pi},
\qquad 0<H<1.
\end{equation}
For standard FBM, normalized by $\Var[B_H(t)]=|t|^{2H}$, the deterministic Wiener integral satisfies
\begin{equation}\label{eq:fbm-isometry}
\E\left[\int_{\mathbb R}f(u)\,dB_H(u)
          \int_{\mathbb R}g(u)\,dB_H(u)\right]
=C_H\int_{\mathbb R}
\widehat f(k)\overline{\widehat g(k)}|k|^{1-2H}\,dk.
\end{equation}
The normalization in \eqref{eq:CH} is consistent with Parseval's identity when $H=1/2$.

For
\[
g_t(u):=\frac{(t-u)^{\alpha-1}e^{-\lambda(t-u)}}{\Gamma(\alpha)}
\mathbf 1_{[0,t]}(u),
\]
define the finite-time transfer function
\begin{equation}\label{eq:G-definition}
G_{\alpha,\lambda}(t,k)
:=\widehat g_t(k)
=\frac{e^{ikt}}{\Gamma(\alpha)}
\int_0^t r^{\alpha-1}e^{-(\lambda+ik)r}\,dr.
\end{equation}
Equivalently,
\begin{equation}\label{eq:G-gamma}
G_{\alpha,\lambda}(t,k)
=e^{ikt}(\lambda+ik)^{-\alpha}
P\bigl(\alpha,(\lambda+ik)t\bigr),
\end{equation}
where $P(a,z)=\gamma(a,z)/\Gamma(a)$ is the regularized lower incomplete gamma function and the principal branch is used for the complex power. Notice that
\[
G_{1,\lambda}(t,k)=\frac{e^{ikt}-e^{-\lambda t}}{\lambda+ik},
\]
but this simplification does not hold for fractional $\alpha$.

\subsection{Model 2: tempered Caputo fractional derivative and fractional Gaussian noise}

\begin{proposition}\label{prop:model2temperedfractionalcaputofractionalGaussian}
Let $0<H<1$, $1-H<\alpha<1$, and $\lambda>0$. The solution of
\begin{equation}\label{eq:model2}
\partial_t^{\alpha,\lambda}X(t)=\xi_H(t),
\qquad X(0)=0,
\end{equation}
where $\xi_H(t)$ denotes fractional Gaussian noise associated with the FBM $B_H(t)$, is
\begin{equation}\label{eq:model2-mild}
X_{\alpha,\lambda,H}(t)
=\frac{1}{\Gamma(\alpha)}
\int_0^t (t-u)^{\alpha-1}e^{-\lambda(t-u)}\,dB_H(u).
\end{equation}
It is a centered Gaussian process. For every $c>0$,
\begin{equation}\label{eq:model2-scaling}
\{X_{\alpha,\lambda,H}(ct)\}_{t\geq0}
\fdd
\{c^{\alpha+H-1}X_{\alpha,c\lambda,H}(t)\}_{t\geq0}.
\end{equation}
Its covariance is
\begin{equation}\label{eq:model2-covariance}
\Cov\bigl(X_{\alpha,\lambda,H}(s),X_{\alpha,\lambda,H}(t)\bigr)
=C_H\int_{\mathbb R}
G_{\alpha,\lambda}(s,k)
\overline{G_{\alpha,\lambda}(t,k)}
|k|^{1-2H}\,dk,
\end{equation}
and therefore
\begin{equation}\label{eq:model2-variance}
\Var[X_{\alpha,\lambda,H}(t)]
=C_H\int_{\mathbb R}
|G_{\alpha,\lambda}(t,k)|^2|k|^{1-2H}\,dk.
\end{equation}
\end{proposition}

\noindent\textbf{Proof.}
The deterministic kernel in \eqref{eq:model2-mild} has Fourier transform \eqref{eq:G-definition}. For fixed $t>0$,
\[
G_{\alpha,\lambda}(t,k)=O(1),\qquad k\to0,
\]
whereas integration by parts, or \eqref{eq:G-gamma}, gives
\[
G_{\alpha,\lambda}(t,k)=O(|k|^{-\alpha}),
\qquad |k|\to\infty.
\]
Hence the integrand in \eqref{eq:model2-variance} is of order $|k|^{1-2H-2\alpha}$ at infinity. It is integrable precisely when $\alpha+H>1$. Equations \eqref{eq:model2-covariance} and \eqref{eq:model2-variance} then follow from \eqref{eq:fbm-isometry}. Finally, the self-similarity of FBM gives \eqref{eq:model2-scaling}. \hfill$\Box$

\subsubsection{Asymptotic behavior of the variance}

Set
\[
\beta:=\alpha+H-1\in(0,1).
\]
The scaling relation implies
\begin{equation}\label{eq:model2-var-scaling}
\Var[X_{\alpha,\lambda,H}(t)]
=t^{2\beta}\Var[X_{\alpha,t\lambda,H}(1)].
\end{equation}
Consequently,
\begin{equation}\label{eq:model2-small-time}
\Var[X_{\alpha,\lambda,H}(t)]
\sim K_{\alpha,H}t^{2\beta},
\qquad t\downarrow0,
\end{equation}
where
\begin{equation}\label{eq:K-alpha-H}
K_{\alpha,H}
:=\Var[X_{\alpha,0,H}(1)]
=C_H\int_{\mathbb R}
|G_{\alpha,0}(1,k)|^2|k|^{1-2H}\,dk.
\end{equation}
For $H>1/2$, this constant can also be written as
\begin{equation}\label{eq:K-alpha-H-explicit}
K_{\alpha,H}
=\frac{H\Gamma(2H)}
{(\alpha+H-1)\Gamma(\alpha)\Gamma(\alpha+2H-1)}.
\end{equation}
At $H=1/2$, \eqref{eq:K-alpha-H-explicit} reduces to
\[
K_{\alpha,1/2}
=\frac{1}{(2\alpha-1)\Gamma(\alpha)^2},
\]
which agrees with Model~1.

Since $P(\alpha,(\lambda+ik)t)\to1$ as $t\to\infty$,
\begin{equation}\label{eq:model2-plateau}
\begin{split}
\Var[X_{\alpha,\lambda,H}(t)]
&\longrightarrow \sigma_{2,\infty}^2
:=C_H\int_{\mathbb R}
\frac{|k|^{1-2H}}{(\lambda^2+k^2)^\alpha}\,dk
\\
&=C_H\lambda^{2-2H-2\alpha}
B(1-H,\alpha+H-1).
\end{split}
\end{equation}
Thus the short-time exponent is $2\beta=2(\alpha+H-1)$, while tempering produces bounded long-time fluctuations.
For $H>1/2$, its stationary large-age limit retains long-range dependence, with covariance decaying as $|\tau|^{2H-2}$ at large lags $|\tau|$.

\subsubsection{Numerical example}
\begin{figure}[t]
\centering
\includegraphics[width=0.7\textwidth]{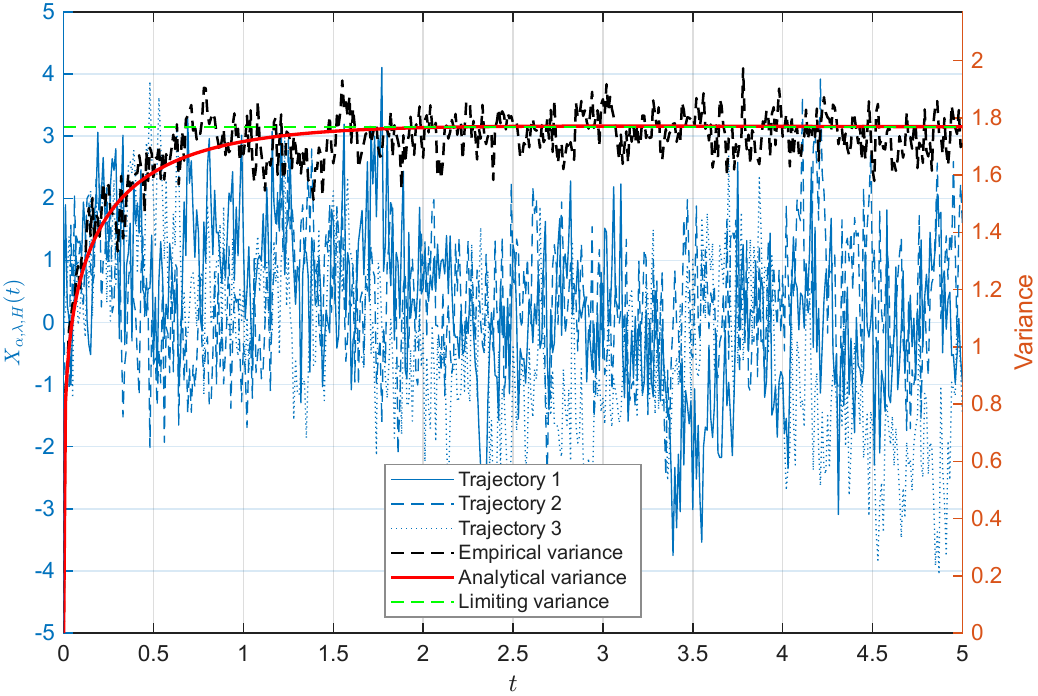}
\caption{Three simulated trajectories of Model~2 for $\alpha=0.7$, $\lambda=0.5$, and $H=0.4$, together with the empirical variance based on $1000$ trajectories, the analytical variance evaluated from \eqref{eq:model2-variance}, and the limiting variance $\sigma_{2,\infty}^2\approx1.77$. Separate vertical axes are used for the trajectories and the variance.}
\label{fig:fig2}
\end{figure}

Figure~\ref{fig:fig2} illustrates the crossover in Model~2. The trajectories were generated using the covariance \eqref{eq:model2-covariance}, and the analytical variance was evaluated numerically from \eqref{eq:model2-variance}. For the displayed parameters, the short-time exponent is $2(0.7+0.4-1)=0.2$.

\subsection{Model 3: tempered Caputo fractional derivative and tempered fractional Gaussian noise}

We use a normalized version of TFBMII \cite{SurgailisFarzadTFSMII}, denoted by $\widetilde B^{\mathrm{II}}_{H,\eta}$, whose deterministic stochastic integrals satisfy
\begin{equation}\label{eq:tfbmii-isometry}
\E\left[\int_{\mathbb R}f(u)\,d\widetilde B^{\mathrm{II}}_{H,\eta}(u)
          \int_{\mathbb R}g(u)\,d\widetilde B^{\mathrm{II}}_{H,\eta}(u)\right]
=C_H\int_{\mathbb R}
\widehat f(k)\overline{\widehat g(k)}
(\eta^2+k^2)^{1/2-H}\,dk.
\end{equation}
With this convention, $\widetilde B^{\mathrm{II}}_{H,0}$ is standard FBM. Equivalently, its harmonizable representation is
\begin{equation}\label{eq:normalized-tfbmii}
\widetilde B^{\mathrm{II}}_{H,\eta}(t)
=\sqrt{C_H}\int_{\mathbb R}
\frac{e^{ikt}-1}{ik}(\eta+ik)^{1/2-H}\,\widehat W(dk),
\end{equation}
where $\widehat W$ is a complex Gaussian white-noise measure with Hermitian symmetry, $\widehat W(-A)=\overline{\widehat W(A)}$ and Lebesgue control measure.

\begin{proposition}\label{prop:model3temperedfractionalcaputofractionalGaussianTFBM}
Let $0<H<1$, $1-H<\alpha<1$, and $\lambda,\eta>0$. The solution of
\begin{equation}\label{eq:modelTFBMII}
\partial_t^{\alpha,\lambda}X(t)=\xi^{\mathrm{II}}_{H,\eta}(t),
\qquad X(0)=0,
\end{equation}
where $\xi^{\mathrm{II}}_{H,\eta}(t)$ denotes tempered fractional Gaussian noise of the second kind associated with $\widetilde B^{\mathrm{II}}_{H,\eta}(t)$, is
\begin{equation}\label{eq:model3-mild}
X_{\alpha,\lambda,H,\eta}(t)
=\frac{1}{\Gamma(\alpha)}
\int_0^t (t-u)^{\alpha-1}e^{-\lambda(t-u)}
\,d\widetilde B^{\mathrm{II}}_{H,\eta}(u).
\end{equation}
It is a centered Gaussian process. For every $c>0$,
\begin{equation}\label{eq:model3-scaling}
\{X_{\alpha,\lambda,H,\eta}(ct)\}_{t\geq0}
\fdd
\{c^{\alpha+H-1}X_{\alpha,c\lambda,H,c\eta}(t)\}_{t\geq0}.
\end{equation}
Its covariance is
\begin{equation}\label{eq:model3-covariance}
\begin{split}
&\Cov\bigl(X_{\alpha,\lambda,H,\eta}(s),
           X_{\alpha,\lambda,H,\eta}(t)\bigr)
\\
&\qquad=C_H\int_{\mathbb R}
G_{\alpha,\lambda}(s,k)
\overline{G_{\alpha,\lambda}(t,k)}
(\eta^2+k^2)^{1/2-H}\,dk,
\end{split}
\end{equation}
and therefore
\begin{equation}\label{eq:model3-variance}
\Var[X_{\alpha,\lambda,H,\eta}(t)]
=C_H\int_{\mathbb R}
|G_{\alpha,\lambda}(t,k)|^2
(\eta^2+k^2)^{1/2-H}\,dk.
\end{equation}
\end{proposition}

\noindent\textbf{Proof.}
Equations \eqref{eq:model3-covariance} and \eqref{eq:model3-variance} follow directly by applying \eqref{eq:tfbmii-isometry} to the deterministic kernels $g_s$ and $g_t$. As $|k|\to\infty$,
\[
|G_{\alpha,\lambda}(t,k)|^2
(\eta^2+k^2)^{1/2-H}
=O(|k|^{1-2H-2\alpha}),
\]
so the same admissibility condition $\alpha+H>1$ is obtained. The harmonizable representation \eqref{eq:normalized-tfbmii} gives
\[
\{\widetilde B^{\mathrm{II}}_{H,\eta}(ct)\}_{t\in\mathbb R}
\fdd
\{c^H\widetilde B^{\mathrm{II}}_{H,c\eta}(t)\}_{t\in\mathbb R},
\]
which yields \eqref{eq:model3-scaling}. \hfill$\Box$

\subsubsection{Asymptotic behavior of the variance}

With $\beta=\alpha+H-1$, the scaling relation gives
\begin{equation}\label{eq:model3-var-scaling}
\Var[X_{\alpha,\lambda,H,\eta}(t)]
=t^{2\beta}
\Var[X_{\alpha,t\lambda,H,t\eta}(1)].
\end{equation}
Hence
\begin{equation}\label{eq:model3-small-time}
\Var[X_{\alpha,\lambda,H,\eta}(t)]
\sim K_{\alpha,H}t^{2\beta},
\qquad t\downarrow0,
\end{equation}
with the same constant $K_{\alpha,H}$ as in Model~2. Thus the additional noise-tempering scale does not change the leading local exponent or coefficient.

For large times,
\begin{equation}\label{eq:model3-plateau}
\Var[X_{\alpha,\lambda,H,\eta}(t)]
\longrightarrow
\sigma_{3,\infty}^2
:=C_H\int_{\mathbb R}
\frac{(\eta^2+k^2)^{1/2-H}}
     {(\lambda^2+k^2)^\alpha}\,dk.
\end{equation}
The parameter $\eta$ can therefore change the crossover and the plateau even though it is absent from the leading short-time law.

\subsubsection{Numerical example}
\begin{figure}[t]
\centering
\includegraphics[width=0.7\textwidth]{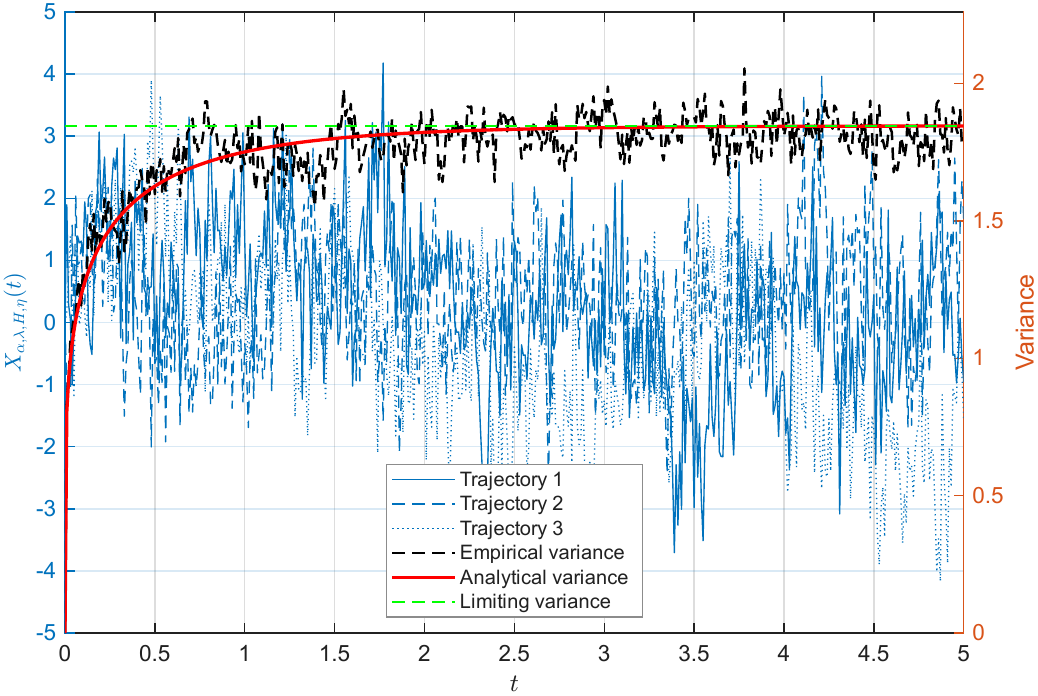}
\caption{Three simulated trajectories of Model~3 for $\alpha=0.7$, $\lambda=0.5$, $H=0.4$, and $\eta=0.6$, together with the empirical variance based on $1000$ trajectories, the analytical variance evaluated from \eqref{eq:model3-variance}, and the limiting variance $\sigma_{3,\infty}^2\approx1.85$. Separate vertical axes are used for the trajectories and the variance.}
\label{fig:fig3}
\end{figure}

Figure~\ref{fig:fig3} illustrates Model~3. The trajectories were generated using the covariance \eqref{eq:model3-covariance}, while the analytical variance was evaluated numerically from \eqref{eq:model3-variance}. For the parameters displayed in Figures~\ref{fig:fig2} and \ref{fig:fig3}, the models have the same short-time exponent $0.2$ but different plateau values due to the additional tempering of the noise in Model~3.

\subsection{Comparison of the three models: effects of \texorpdfstring{$H$ and $\eta$}{H and eta}}
\label{sec:noise-tempering-comparison}

The three models are closely related. With the normalization \eqref{eq:CH}, Model~2 reduces to Model~1 at $H=1/2$. Model~3 reduces to Model~2 as $\eta\downarrow0$; moreover, at $H=1/2$, the additional noise tempering has no effect on the covariance, so all three models coincide in finite-dimensional distributions for common admissible parameters $\alpha$ and $\lambda$.

Let $V_2(t):=\Var[X_{\alpha,\lambda,H}(t)]$ and $V_3(t):=\Var[X_{\alpha,\lambda,H,\eta}(t)]$. Comparing \eqref{eq:model2-variance} and \eqref{eq:model3-variance}, we obtain
\begin{equation}\label{eq:noise-tempering-variance-difference}
\begin{split}
V_3(t)-V_2(t)
&=C_H\int_{\mathbb R}|G_{\alpha,\lambda}(t,k)|^2
\left[(\eta^2+k^2)^{1/2-H}-|k|^{1-2H}\right]dk.
\end{split}
\end{equation}
Since $\eta^2+k^2>k^2$ for $\eta>0$, the sign of the difference in the integrand is determined by $1/2-H$. Hence, for every $t>0$ and $\eta>0$ in the common admissible parameter range,
\begin{equation}\label{eq:noise-tempering-order}
\begin{cases}
V_3(t)>V_2(t), & 0<H<1/2,\\
V_3(t)=V_2(t), & H=1/2,\\
V_3(t)<V_2(t), & 1/2<H<1.
\end{cases}
\end{equation}
The same strict inequalities (and equality at $H=1/2$) hold for the limiting variances in \eqref{eq:model2-plateau} and \eqref{eq:model3-plateau}. Furthermore, for fixed $\alpha,\lambda,H$, the variance of Model~3 at each positive time and its limiting variance are increasing functions of $\eta$ for $H<1/2$, decreasing functions for $H>1/2$, and independent of $\eta$ for $H=1/2$. In particular, tempering of antipersistent fractional Gaussian noise increases the variance, whereas tempering of persistent fractional Gaussian noise decreases it. In spectral terms, tempering enhances the low-frequency components of antipersistent fractional Gaussian noise: the spectral density $C_H|k|^{1-2H}$ vanishes at $k=0$ for $H<1/2$, whereas $C_H(\eta^2+k^2)^{1/2-H}$ has the positive value $C_H\eta^{1-2H}$ there. For $H>1/2$, tempering instead removes the low-frequency divergence of the spectrum.

Although Models~2 and~3 have the same leading short-time variance, the leading difference between them can be quantified. From \eqref{eq:G-definition}, $t^{-\alpha}G_{\alpha,\lambda}(t,k)\to 1/\Gamma(\alpha+1)$ for each fixed $k$ as $t\downarrow0$, and $|G_{\alpha,\lambda}(t,k)|\leq t^\alpha/\Gamma(\alpha+1)$. The difference of the spectral weights in \eqref{eq:noise-tempering-variance-difference} is integrable: it is locally integrable at zero for $0<H<1$ and is $O(|k|^{-1-2H})$ at infinity. Thus, dominated convergence yields
\begin{equation}\label{eq:noise-tempering-small-time-difference}
V_3(t)-V_2(t)=A_{\alpha,H,\eta}t^{2\alpha}+o(t^{2\alpha}),
\qquad t\downarrow0,
\end{equation}
where
\begin{equation}\label{eq:noise-tempering-A}
A_{\alpha,H,\eta}
=\frac{C_H}{\Gamma(\alpha+1)^2}
\int_{\mathbb R}\left[(\eta^2+k^2)^{1/2-H}-|k|^{1-2H}\right]dk.
\end{equation}
The integral vanishes as $\eta\downarrow0$, as seen by substituting $k=\eta q$. Differentiating it with respect to $\eta>0$ and integrating back from $\eta=0$ gives
\begin{equation}\label{eq:noise-tempering-A-explicit}
A_{\alpha,H,\eta}
=\frac{C_H(1-2H)\sqrt{\pi}\,\Gamma(H)}
{(2-2H)\Gamma(\alpha+1)^2\Gamma(H+1/2)}\,
\eta^{2-2H}.
\end{equation}
Thus the sign of $A_{\alpha,H,\eta}$ agrees with \eqref{eq:noise-tempering-order}. For $H=1/2$ the difference is identically zero. For $H\neq1/2$, the difference is of smaller order than the common leading short-time variance, since $2\alpha-2\beta=2-2H>0$. This explains why the effect of noise tempering cannot be identified from the leading short-time scaling alone.

The dependence of the limiting variance of Model~2 on $H$ is more subtle. For fixed $0<\alpha<1$ and $\lambda>0$, the beta function in \eqref{eq:model2-plateau} satisfies $B(1-H,\beta)\sim1/\beta$ as $\beta=\alpha+H-1\downarrow0$. Consequently,
\begin{equation}\label{eq:model2-critical-plateau}
\sigma_{2,\infty}^2\sim
\frac{C_{1-\alpha}}{\alpha+H-1},
\qquad H\downarrow1-\alpha.
\end{equation}
The plateau therefore diverges as the boundary of the admissible parameter region is approached.

\begin{figure}[t]
\centering
\includegraphics[width=0.98\textwidth]{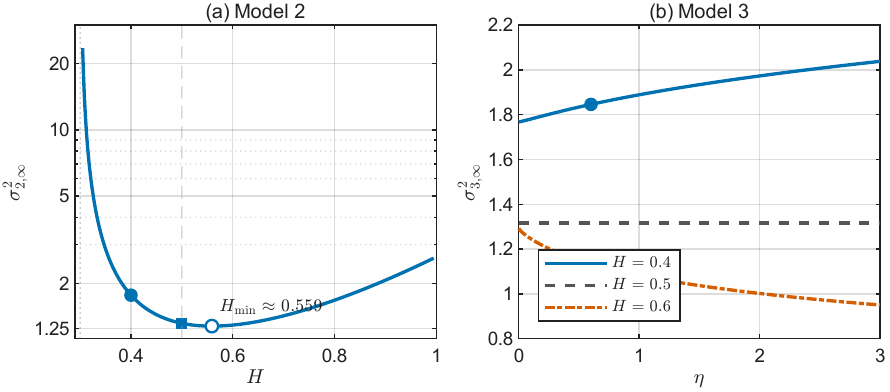}
\caption{Dependence of the limiting variances on the parameters of the driving noise for $\alpha=0.7$ and $\lambda=0.5$. (a) The limiting variance of Model~2 as a function of $H$ on a logarithmic vertical scale, with the admissibility boundary $H=0.3$ indicated by a dotted line. The filled circle and square mark $H=0.4$ and $H=1/2$, respectively; the open circle marks the numerical minimum at $H\approx0.559$. (b) The limiting variance of Model~3 as a function of $\eta$ for $H=0.4$, $0.5$, and $0.6$. The values at $\eta=0$ coincide with those of Model~2. The filled circle indicates the limiting variance for
$H=0.4$ and $\eta=0.6$, as in Figure~\ref{fig:fig3}.}
\label{fig:fig4}
\end{figure}

Comparing Figures~\ref{fig:fig1}--\ref{fig:fig3}, for the same $\alpha=0.7$ and $\lambda=0.5$, replacing Gaussian white noise by antipersistent fractional Gaussian noise with $H=0.4$ increases the limiting variance from approximately $1.32$ to $1.77$. At the same time, the short-time MSD exponent decreases from $0.4$ to $0.2$. This is consistent with the slower decay of the spectral integrand at high frequencies in Model~2: it is of order $|k|^{-1.2}$ rather than $|k|^{-1.4}$ in Model~1. The additional high-frequency contribution outweighs the reduction at low frequencies for these parameters. The dependence on $H$ is not monotonic, however: Figure~\ref{fig:fig4}(a) shows a numerical minimum at $H\approx0.559$, where $\sigma_{2,\infty}^2\approx1.278$. At $H=1/2$, the plateau agrees with Model~1.

Introducing the additional noise-tempering parameter $\eta=0.6$ increases the limiting variance further, to approximately $1.85$, in agreement with \eqref{eq:noise-tempering-order}. The short-time exponent remains $0.2$, with $V_3(t)-V_2(t)\sim0.05672\,t^{1.4}$ for these parameters. Figure~\ref{fig:fig4}(b) illustrates the three different effects of increasing $\eta$ according to whether $H<1/2$, $H=1/2$, or $H>1/2$.

Finally, the variance need not approach its plateau monotonically. In Model~1, the variance is strictly increasing by \eqref{eq:model1-variance}. For the parameters in Figure~\ref{fig:fig2}, numerical evaluation of the variance in Model~2 yields $V_2(3)\approx1.77145$ and $V_2(5)\approx1.76934$, both slightly above the limiting value $\sigma_{2,\infty}^2\approx1.76750$. This small overshoot, which is barely visible on the scale of Figure~\ref{fig:fig2}, is consistent with the presence of negative correlations in the driving noise. It illustrates that the long-time variance plateau need not be a pointwise upper bound.

\section{Comparison with tempered fractional Brownian motions}
\label{sec:comp}

Following \cite{Macioszek2025Testing}, we compare the three Langevin-type models with three classes of tempered fractional Brownian motion. All six processes have short-time power-law variance, but their long-time regimes are not universal. Models~1--3 and TFBM of the first kind approach finite variance plateaus, whereas TFBM of the second and third kinds have asymptotically linear variance. Tempering can therefore produce either bounded fluctuations or an effective normal-diffusion regime, depending on where it is introduced. In this comparison, $0<H<1$ for TFBMI and TFBMII, and $1/2<H<1$ for TFBMIII.

The moving-average normalizations in this section follow \cite{Macioszek2025Testing}. They differ from the standardized convention used for $B_H$ and $\widetilde B^{\mathrm{II}}_{H,\eta}$ in Models~2--3 by deterministic multiplicative constants. These constants affect variance coefficients but not scaling exponents or the qualitative long-time regimes.

The tempered fractional Brownian motion of the first kind (TFBMI) is the Gaussian process \cite{MeerschaertsabzikarTFBM}
\begin{equation}\label{eq:TFBMI-def}
B^{\mathrm I}_{H,\lambda}(t)
:=\int_{\mathbb R}g^{\mathrm I}_{H,\lambda,t}(s)\,dB_s,
\end{equation}
where
\begin{equation}
 g^{\mathrm I}_{H,\lambda,t}(s)
:=(t-s)_+^{H-1/2}e^{-\lambda(t-s)_+}
-(-s)_+^{H-1/2}e^{-\lambda(-s)_+}.
\end{equation}
The tempered fractional Brownian motion of the second kind (TFBMII) is \cite{SurgailisFarzadTFSMII}
\begin{equation}\label{eq:TFBMII-def}
B^{\mathrm{II}}_{H,\lambda}(t)
:=\int_{\mathbb R}g^{\mathrm{II}}_{H,\lambda,t}(s)\,dB_s,
\end{equation}
with
\begin{equation}\label{eq:TFBMII-kernel}
\begin{split}
g^{\mathrm{II}}_{H,\lambda,t}(s)
&:=(t-s)_+^{H-1/2}e^{-\lambda(t-s)_+}
-(-s)_+^{H-1/2}e^{-\lambda(-s)_+}
\\
&\quad+\lambda\int_0^t
(u-s)_+^{H-1/2}e^{-\lambda(u-s)_+}\,du.
\end{split}
\end{equation}
The compensating integral in \eqref{eq:TFBMII-kernel} is responsible for the qualitative difference between TFBMI and TFBMII at low frequencies and large times \cite{SurgailisFarzadTFSMII,Azmoodeh2022}.

For the third comparison process, denoted by TFBMIII, we use the exponentially tempered generalized Langevin model of \cite{molina}, which yields the variance formula in \cite[Eq.~(8)]{Macioszek2025Testing}. It satisfies the overdamped generalized Langevin equation
\begin{equation}\label{eq:TFBMIII-def}
m\int_0^t\gamma_H(t-u)\frac{d}{du}B^{\mathrm{III}}_{H,\lambda}(u)\,du
=\zeta_{H,\lambda}(t),
\qquad B^{\mathrm{III}}_{H,\lambda}(0)=0,
\end{equation}
where the noise $\zeta_{H,\lambda}(t)$ and the friction kernel satisfy the fluctuation--dissipation relation
\begin{equation}\label{eq:TFBMIII-FDT}
\E[\zeta_{H,\lambda}(t)\zeta_{H,\lambda}(s)]
=k_{\mathrm B}T\,m\,\gamma_H(|t-s|),
\end{equation}
and
\begin{equation}\label{eq:TFBMIII-kernel}
\gamma_H(\tau)
=\frac{\Gamma_H}{\Gamma(2H-1)}
\tau^{2H-2}e^{-\lambda\tau},
\qquad \tau>0,
\qquad \frac12<H<1.
\end{equation}
In the dimensionless units $k_{\mathrm B}T/(m\Gamma_H)=1$, its variance is
\begin{equation}\label{eq:VarIII}
\Var\bigl(B^{\mathrm{III}}_{H,\lambda}(t)\bigr)
=2t^{2-2H}E^{1-2H}_{1,3-2H}(-\lambda t),
\end{equation}
where
\begin{equation}\label{eq:ML}
E^\delta_{a,b}(z)
:=\sum_{n=0}^\infty
\frac{(\delta)_n}{\Gamma(an+b)}\frac{z^n}{n!},
\qquad
(\delta)_n:=\frac{\Gamma(\delta+n)}{\Gamma(\delta)}.
\end{equation}
This GLE differs from the direct integral of Gaussian noise in \cite[Definition~2.3]{Macioszek2025Testing}, whose short-time variance has exponent $2H$ instead of $2-2H$.

For TFBMI and TFBMII the scaling relation can be written as
\begin{equation}\label{eq:scaling}
\Var[X_{H,\lambda}(t)]=t^{2H}C_t^2,
\end{equation}
where the explicit functions $C_t^2$ are given in \cite{Macioszek2025Testing}. Their asymptotic consequences are sufficient for the present comparison. For TFBMI,
\begin{align}
\Var[B^{\mathrm I}_{H,\lambda}(t)]
&\sim c_0^{\mathrm I}(H)t^{2H},
&&t\downarrow0,
\label{eq:asympI-small}
\\
\Var[B^{\mathrm I}_{H,\lambda}(t)]
&\longrightarrow
\sigma_{\mathrm I,\infty}^2
:=\frac{2\Gamma(2H)}{(2\lambda)^{2H}},
&&t\to\infty,
\label{eq:asympI-large}
\end{align}
where
\[
c_0^{\mathrm I}(H)
=-\frac{\Gamma(H+1/2)\Gamma(-H)}{\sqrt\pi\,2^{2H}}.
\]
For TFBMII,
\begin{align}
\Var[B^{\mathrm{II}}_{H,\lambda}(t)]
&\sim c_0^{\mathrm{II}}(H)t^{2H},
&&t\downarrow0,
\label{eq:asympII-small}
\\
\Var[B^{\mathrm{II}}_{H,\lambda}(t)]
&\sim \lambda^{1-2H}\Gamma^2(H+1/2)t,
&&t\to\infty,
\label{eq:asympII-large}
\end{align}
where
\[
c_0^{\mathrm{II}}(H)
=\frac{\Gamma(1-H)\Gamma(H+1/2)}
{\sqrt\pi\,H\,2^{2H}}.
\]
Finally, \eqref{eq:VarIII} gives
\begin{align}
\Var[B^{\mathrm{III}}_{H,\lambda}(t)]
&\sim \frac{2}{\Gamma(3-2H)}t^{2-2H},
&&t\downarrow0,
\label{eq:asympIII-small}
\\
\Var[B^{\mathrm{III}}_{H,\lambda}(t)]
&\sim2\lambda^{2H-1}t,
&&t\to\infty.
\label{eq:asympIII-large}
\end{align}

Table~\ref{tab:tfbms} summarizes the leading variance asymptotics. Models~2 and~3 have the same local exponent and, under the normalization used in Section~\ref{sec:models}, the same leading coefficient. The additional tempering of the noise in Model~3 can thus be distinguished through the crossover, covariance structure, and plateau value rather than the leading local law.

\begin{table}[ht]
\centering
\small
\caption{Leading short- and long-time variance asymptotics. For TFBMI and TFBMII, $0<H<1$; for TFBMIII, $1/2<H<1$.}
\label{tab:tfbms}
\begin{tabular}{>{\raggedright\arraybackslash}p{2.2cm} >{\raggedright\arraybackslash}p{5.75cm} >{\raggedright\arraybackslash}p{5.75cm}}
\toprule
\textbf{Process} & \textbf{$t\downarrow0$} & \textbf{$t\to\infty$}\\
\midrule
Model~1 &
$\displaystyle \frac{t^{2\alpha-1}}{(2\alpha-1)\Gamma(\alpha)^2}$ &
$\displaystyle \sigma_{1,\infty}^2$
\\[1.2ex]
Model~2 &
$\displaystyle K_{\alpha,H}t^{2(\alpha+H-1)}$ &
$\displaystyle \sigma_{2,\infty}^2$
\\[1.2ex]
Model~3 &
$\displaystyle K_{\alpha,H}t^{2(\alpha+H-1)}$ &
$\displaystyle \sigma_{3,\infty}^2$
\\[1.2ex]
TFBMI &
$\displaystyle c_0^{\mathrm I}(H)t^{2H}$ &
$\displaystyle \sigma_{\mathrm I,\infty}^2$
\\[1.2ex]
TFBMII &
$\displaystyle c_0^{\mathrm{II}}(H)t^{2H}$ &
$\displaystyle \lambda^{1-2H}\Gamma^2(H+1/2)t$
\\[1.2ex]
TFBMIII &
$\displaystyle \frac{2}{\Gamma(3-2H)}t^{2-2H}$ &
$\displaystyle 2\lambda^{2H-1}t$
\\
\bottomrule
\end{tabular}
\end{table}

\section{Conclusions}
\label{sec:con}

We introduced three Gaussian Langevin-type models based on the tempered Caputo fractional derivative, driven by Gaussian white noise, fractional Gaussian noise, and tempered fractional Gaussian noise of the second kind, respectively. Their solutions with zero initial conditions are stochastic convolutions of Riemann--Liouville type. A general-order definition of the tempered Caputo fractional derivative was used so that Model~1 is consistently formulated for every $\alpha>1/2$, rather than only for $0<\alpha<1$. Models~2 and~3 were retained in the fractional-order range $0<\alpha<1$, where their finite-time spectral kernels have the endpoint behavior used in the existence analysis.

For Model~1, the variance is available in closed form in terms of the lower incomplete gamma function, behaves as $t^{2\alpha-1}$ at short times, and converges to a finite plateau. The range $1/2<\alpha<3/2$ coincides with the conventional Riemann--Liouville FBM parametrization $H=\alpha-1/2\in(0,1)$, whereas $\alpha\geq3/2$ leads naturally to questions involving higher-order increments. Thus the extension in $\alpha$ is not merely formal: it connects the tempered model directly with the full admissible FLEFE range studied in the untempered setting \cite{wei}.

For Models~2 and~3, the common admissibility condition is $\alpha+H>1$. Their covariance functions are governed by the finite-time transfer function $G_{\alpha,\lambda}(t,k)$, which contains a regularized incomplete gamma function and reduces to the elementary Ornstein--Uhlenbeck-type factor only when $\alpha=1$. Both models satisfy
\[
\Var[X(t)]\sim K_{\alpha,H}t^{2(\alpha+H-1)},
\qquad t\downarrow0,
\]
and both converge to finite long-time variance plateaus. Under the normalized TFBMII convention, the additional tempering of the driving noise in Model~3 leaves the leading local law unchanged but can modify the covariance at finite times and the plateau value. We have established that, for fixed $\alpha,\lambda,H$, the variance at each positive time and the limiting variance increase with the noise-tempering parameter $\eta$ for $H<1/2$ and decrease for $H>1/2$, while all three models coincide at $H=1/2$ for common admissible parameters. The difference between the variances of Models~3 and~2 is of order $t^{2\alpha}$ at short times for $H\neq1/2$. In addition, the limiting variance of Model~2 diverges as $H\downarrow1-\alpha$ and may depend non-monotonically on $H$, as illustrated in Figure~\ref{fig:fig4}.

The literature comparison shows why the location and form of
tempering must be specified explicitly. Exponential tempering of
power-law waiting times can produce a crossover from subdiffusion
to normal diffusion \cite{Meerschaert2008TemperedAD}.
Asymptotically normal diffusion also occurs in free-particle
generalized Langevin models with exponentially tempered memory
kernels \cite{Liemert2017TemperedMemory,molina}.
Tempering the moving-average kernel of TFBMI instead yields
a bounded long-time variance
\cite{MeerschaertsabzikarTFBM,Chen2017Localization},
whereas the generalized Langevin construction of Chen et al.,
with the friction kernel linked to tempered fractional Gaussian
noise by the fluctuation--dissipation relation, exhibits ballistic
long-time growth \cite{Chen2017Localization}. In the present family, Models~1--3 and TFBMI approach bounded variance, whereas TFBMII and the exponentially tempered generalized Langevin model have asymptotically linear MSD. Consequently, a local log--log slope is insufficient to identify the tempering mechanism: the full MSD crossover, covariance, or time-averaged observables are required.

These observations suggest several directions for further work. The covariance-, detrended-moving-average-, and time-averaged-MSD procedures developed for TFBM classes \cite{Macioszek2025Testing} can be adapted to compare the Langevin-type models introduced here. It would also be useful to derive sharp rates of convergence to the plateaus in Models~2 and~3 and to study aging and ergodicity for the tempered models initialized at $t=0$, extending the corresponding analysis of the untempered FLEFE \cite{wei}.

\bibliographystyle{abbrv}
\bibliography{tempered}

\end{document}